\documentclass[11pt,leqno]{article}
\usepackage[margin=1in]{geometry} 
\usepackage{amssymb,amsfonts,amsmath,bbm,mathrsfs,stmaryrd,mathtools}
\usepackage{xcolor}
\usepackage{url}

\usepackage{graphicx}

\usepackage{accents}

\usepackage{extarrows}

\usepackage[shortlabels]{enumitem}
\usepackage{tensor}

\usepackage{xr}
\usepackage[T1]{fontenc}
\usepackage[utf8]{inputenc}

\usepackage[colorlinks,
linkcolor=black!75!red,
citecolor=blue,
pdftitle={},
pdfproducer={pdfLaTeX},
pdfpagemode=None,
bookmarksopen=true,
bookmarksnumbered=true,
backref=page]{hyperref}

\usepackage{tikz}
\usetikzlibrary{arrows,calc,decorations.pathreplacing,decorations.markings,decorations.shapes,intersections,shapes.geometric,through,fit,shapes.symbols,positioning,decorations.pathmorphing}

\DeclareFontEncoding{FMS}{}{}
\DeclareFontSubstitution{FMS}{futm}{m}{n}
\DeclareFontEncoding{FMX}{}{}
\DeclareFontSubstitution{FMX}{futm}{m}{n}

\DeclareSymbolFont{triplebar}{FMS}{futm}{m}{n}
\DeclareSymbolFont{triplebarext}{FMX}{futm}{m}{n}

\DeclareMathDelimiter{\vvvert}{\mathord}
  {triplebar}{152}{triplebarext}{147}

\makeatletter
\newlength\zig@L
\newlength\zig@La
\newlength\zig@Lb

\newcommand{\xzigrightarrow}[2][]{%
  \mathrel{%
    \settowidth{\zig@La}{$\scriptstyle #2$}%
    \settowidth{\zig@Lb}{$\scriptstyle #1$}%
    \zig@L=\zig@La\relax
    \ifdim\zig@Lb>\zig@L \zig@L=\zig@Lb\fi
    \advance\zig@L by 2.2em\relax
    \tikz[baseline=-0.65ex]{%
      \draw[->,
            line cap=round,
            decorate,
            decoration={zigzag,segment length=4pt,amplitude=1.1pt}]%
        (0,0) -- (\zig@L,0)
        node[midway,above=2pt] {$\scriptstyle #2$}%
        \if\relax\detokenize{#1}\relax\else
          node[midway,below=2pt] {$\scriptstyle #1$}%
        \fi
      ;
    }%
  }%
}
\makeatother

\makeatletter
\newcommand{\squigjoin}{1mu} 

\def\sqleft@{\sim}                    
\def\sqmid@{\sim\mkern-\squigjoin}    

\def\rightsquigarrowfill@{%
  \arrowfill@{\sqleft@}{\sqmid@}{\mkern-4mu\succ}%
}

\newcommand{\xrightsquigarrow}[2][]{%
  \ext@arrow 0359\rightsquigarrowfill@{#1}{#2}%
}
\makeatother

\makeatletter
\newcommand*\circled[1]{\tikz[baseline=(char.base)]{
    \node[shape=circle, draw, inner sep=0pt, 
    minimum height={\f@size},] (char) {\vphantom{WAH1g}#1};}}
\makeatother

\makeatletter
\DeclareRobustCommand\widecheck[1]{{\mathpalette\@widecheck{#1}}}
\def\@widecheck#1#2{%
    \setbox\z@\hbox{\m@th$#1#2$}%
    \setbox\tw@\hbox{\m@th$#1%
       \widehat{%
          \vrule\@width\z@\@height\ht\z@
          \vrule\@height\z@\@width\wd\z@}$}%
    \dp\tw@-\ht\z@
    \@tempdima\ht\z@ \advance\@tempdima2\ht\tw@ \divide\@tempdima\thr@@
    \setbox\tw@\hbox{%
       \raise\@tempdima\hbox{\scalebox{1}[-1]{\lower\@tempdima\box
\tw@}}}%
    {\ooalign{\box\tw@ \cr \box\z@}}}
\makeatother

\usepackage{braket}

\usepackage[amsmath,thmmarks,hyperref]{ntheorem}
\usepackage{cleveref}

\newcommand\nthalias[1]{\AddToHook{env/#1/begin}{\crefalias{lemma}{#1}}}

\nthalias{definition}
\nthalias{example}
\nthalias{examples}
\nthalias{remark}
\nthalias{remarks}
\nthalias{convention}
\nthalias{notation}
\nthalias{construction}
\nthalias{sketch}
\nthalias{theoremN}
\nthalias{propositionN}
\nthalias{corollaryN}
\nthalias{lemma}
\nthalias{proposition}
\nthalias{corollary}
\nthalias{theorem}
\nthalias{conjecture}
\nthalias{question}
\nthalias{assumption}

\creflabelformat{enumi}{#2#1#3}

\crefname{section}{Section}{Sections}
\crefformat{section}{#2Section~#1#3} 
\Crefformat{section}{#2Section~#1#3} 

\crefname{subsection}{\S}{\S\S}
\AtBeginDocument{%
  \crefformat{subsection}{#2\S#1#3}%
  \Crefformat{subsection}{#2\S#1#3}%
}

\crefname{subsubsection}{\S}{\S\S}
\AtBeginDocument{%
  \crefformat{subsubsection}{#2\S#1#3}%
  \Crefformat{subsubsection}{#2\S#1#3}%
}

\theoremstyle{plain}

\newtheorem{lemma}{Lemma}[section]
\newtheorem{proposition}[lemma]{Proposition}

\newtheorem{theorem}[lemma]{Theorem}

\theoremstyle{plain}
\theoremnumbering{Alph}
\newtheorem{theoremN}{Theorem}

\theoremstyle{plain}
\theorembodyfont{\upshape}
\theoremsymbol{\ensuremath{\blacklozenge}}

\newtheorem{remark}[lemma]{Remark}
\newtheorem{remarks}[lemma]{Remarks}

\crefname{definition}{definition}{definitions}
\crefformat{definition}{#2definition~#1#3} 
\Crefformat{definition}{#2Definition~#1#3} 

\crefname{ex}{example}{examples}
\crefformat{example}{#2example~#1#3} 
\Crefformat{example}{#2Example~#1#3} 

\crefname{exs}{example}{examples}
\crefformat{examples}{#2example~#1#3} 
\Crefformat{examples}{#2Example~#1#3} 

\crefname{remark}{remark}{remarks}
\crefformat{remark}{#2remark~#1#3} 
\Crefformat{remark}{#2Remark~#1#3} 

\crefname{remarks}{remark}{remarks}
\crefformat{remarks}{#2remark~#1#3} 
\Crefformat{remarks}{#2Remark~#1#3} 

\crefname{convention}{convention}{conventions}
\crefformat{convention}{#2convention~#1#3} 
\Crefformat{convention}{#2Convention~#1#3} 

\crefname{notation}{notation}{notations}
\crefformat{notation}{#2notation~#1#3} 
\Crefformat{notation}{#2Notation~#1#3} 

\crefname{table}{table}{tables}
\crefformat{table}{#2table~#1#3} 
\Crefformat{table}{#2Table~#1#3}

\crefname{lemma}{lemma}{lemmas}
\crefformat{lemma}{#2lemma~#1#3} 
\Crefformat{lemma}{#2Lemma~#1#3} 

\crefname{proposition}{proposition}{propositions}
\crefformat{proposition}{#2proposition~#1#3} 
\Crefformat{proposition}{#2Proposition~#1#3} 

\crefname{propositionN}{proposition}{propositions}
\crefformat{propositionN}{#2proposition~#1#3} 
\Crefformat{propositionN}{#2Proposition~#1#3} 

\crefname{corollary}{corollary}{corollaries}
\crefformat{corollary}{#2corollary~#1#3} 
\Crefformat{corollary}{#2Corollary~#1#3} 

\crefname{corollaryN}{corollary}{corollaries}
\crefformat{corollaryN}{#2corollary~#1#3} 
\Crefformat{corollaryN}{#2Corollary~#1#3} 

\crefname{theorem}{theorem}{theorems}
\crefformat{theorem}{#2theorem~#1#3} 
\Crefformat{theorem}{#2Theorem~#1#3} 

\crefname{theoremN}{theorem}{theorems}
\crefformat{theoremN}{#2theorem~#1#3} 
\Crefformat{theoremN}{#2Theorem~#1#3} 

\crefname{enumi}{}{}
\crefformat{enumi}{#2#1#3}
\Crefformat{enumi}{#2#1#3}

\crefname{assumption}{assumption}{Assumptions}
\crefformat{assumption}{#2assumption~#1#3} 
\Crefformat{assumption}{#2Assumption~#1#3} 

\crefname{construction}{construction}{Constructions}
\crefformat{construction}{#2construction~#1#3} 
\Crefformat{construction}{#2Construction~#1#3} 

\crefname{sketch}{sketch}{Sketches}
\crefformat{sketch}{#2sketch~#1#3} 
\Crefformat{sketch}{#2Sketch~#1#3} 

\crefname{question}{question}{Questions}
\crefformat{question}{#2question~#1#3} 
\Crefformat{question}{#2Question~#1#3} 

\crefname{equation}{}{}
\crefformat{equation}{(#2#1#3)} 
\Crefformat{equation}{(#2#1#3)}

\numberwithin{equation}{section}

\theoremstyle{nonumberplain}
\theoremsymbol{\ensuremath{\blacksquare}}

\newtheorem{proof}{Proof}
\newcommand\pf[1]{\newtheorem{#1}{Proof of \Cref{#1}}}

\newcommand\bC{{\mathbb C}}

\newcommand\bZ{{\mathbb Z}}

\newcommand\cL{{\mathcal L}}

\newcommand{\comment}[1]{}

\title{Tracial almost-normality for approximately spherical commuting operators}
\author{Alexandru Chirvasitu}

\begin{document}

\date{}

\newcommand{\Addresses}{{
  \bigskip
  \footnotesize

  \textsc{Department of Mathematics, University at Buffalo}
  \par\nopagebreak
  \textsc{Buffalo, NY 14260-2900, USA}  
  \par\nopagebreak
  \textit{E-mail address}: \texttt{achirvas@buffalo.edu}

}}

\maketitle

\begin{abstract}
  We prove two results concerning the $L^2$-closeness of almost-spherical finite commuting operator tuples $(a_i)$ to commuting normal tuples $(b_i)$: (1) if $\sum_{i=1}^m a_i^* a_i$ is almost-scalar in a tracial $W^*$-algebra in the sense that its numerical-range diameter $D$ is small, the $b_i$ can be chosen $\sqrt{D}$-$L^2$-close to the $a_i$; and (2) in matrix algebras, the $L^2$-smallness of $\sum_{i=1}^m a_i^* a_i-1$ entails $L^2$-closeness to commuting normal tuples with estimates independent of the matrix size, providing a Hilbert-Schmidt stability result of Hyers-Ulam type.

  (1), in particular, generalizes results of Fraas (exact spherical matrix tuples) and the author's (matrix ambient space), as well as the exactly spherical analogue in tracial von Neumann algebras available in the literature.
\end{abstract}


\vspace{.5cm}

\noindent{MSC 2020: 46L10; 46L51; 47B15; 47A10; 47A12; 47A46; 15A60; 15A03


  
}


\section*{Introduction}

One motivating precursor for the present note is a species of ``normal rigidity'' \cite[Theorem 1]{fraas2023commuting} exhibited by \emph{spherical} commuting $n\times n$-matrix families $(A_i)_i$: if $\sum A_i^* A_i$ is a scalar, the $A_i$ are normal (so generate a commutative $C^*$-algebra, per \emph{Fuglede-Putnam} \cite[Problem 192]{hal_hspb_2e_1982}). That result, motivated in loc. cit. by considerations having to do with the \emph{Kraus operators} familiar in work on quantum information theory \cite{bz_geom-qtm_2e_2017,wld_qit_2e_2017}, generalizes in a number of ways:
\begin{itemize}[wide]
\item It obtains for commuting families in \emph{finite} von Neumann algebras in the sense of \cite[Definition V.1.16]{tak1}, as a consequence of \cite[Theorem 1.2(2)]{MR2336578} in conjunction with \cite[Remark post Theorem 3]{MR288588}.

\item The analogous result also holds for compact operators, by \cite[Theorem 1.2]{MR4285862} via the same \cite[Theorem 1.2(2)]{MR2336578}.

\item Finally, and more directly topical to the current paper, \cite[Theorem A]{MR4793775} gives a quantitative numerical-range-bounded estimate for how close a commuting family is to a normal commuting family. 
\end{itemize}

One of the note's main results is a von-Neumann amplification of the latter result, valid for finite commuting tuples in tracial $W^*$-algebras.

\begin{theoremN}\label{thn:nrng.cntrl.nrm}
  Let $(M,\tau)$ be a von Neumann algebra equipped with a faithful normal tracial state and $a_i\in M$ a finite commuting family therein. There is a commuting normal family $b_i\in M$ satisfying
  \begin{equation*}
    \left\vvvert \left(a_i-b_i\right)_{i\in I}\right\vvvert^2_{2,\tau}
    :=
    \sum_i \left\|a_i-b_i\right\|^2_{2,\tau}
    \le
    \mathrm{diam}~W\left(\sum_i a_i^* a_i\right),
  \end{equation*}
  with the numerical range assessed relative to any concrete realization on a Hilbert space. 
\end{theoremN}

The proof proceeds as an adaptation of its finite-dimensional counterpart, substituting the upper-triangularization machinery of \cite{MR4152539} for the elementary variant operative in the matrix setup; the outcome is the more precise statement in \Cref{th:expect.cls}. 

The second main result is motivated by what might be regarded as a bit of a regime discrepancy in \Cref{thn:nrng.cntrl.nrm}: while the display's left-hand side is a \emph{tracial}, and hence $L^2$-type entity, the right-hand side is better regarded as a uniform invariant. Formally: $t\mapsto \overline{W(t)}$ is norm-to-Vietoris continuous, but not weakly/strongly so (on infinite-dimensional Hilbert spaces) \cite[Solution 220]{hal_hspb_2e_1982}.

It seems natural, then, to investigate whether $L^2$ scalar closeness on the right entails $L^2$ approximability by commuting normal operators. One formulation of the affirmative answer is as follows.

\begin{theorem}\label{th:l2l2}
  Let $s\in\bZ_{\ge 0}$. For every $\varepsilon>0$ there is a $\delta=\delta(\varepsilon,s)>0$ such that
  \begin{itemize}[wide]
  \item for all commuting matrix $s$-tuples $(a_i)_{1\le i\le s}\subseteq M_n$ of arbitrary size;
  \item satisfying $\left\|\sum_i a^*_i a_i-1\right\|_2<\delta$
  \end{itemize}
  there are commuting normal operators $b_i\in M_n$, $1\le i\le s$ with
  \begin{equation*}
    \left\vvvert\left(a_i-b_i\right)_i\right\vvvert_2
    :=
    \left(\sum_i \left\|a_i-b_i\right\|_2^2\right)^{\frac 12}    
    <\varepsilon.
  \end{equation*}
\end{theorem}

The proof is again primarily $W^*$-theoretic in nature, leveraging hypothetical counterexamples into inconsistent structures internal to tracial ultraproducts.

\Cref{th:l2l2} can be regarded as an $L^2$-scoped \emph{stability} result, in the sense of Hyers-Ulam-Rassias. The pattern is familiar (e.g. closeness to commutativity given almost-commutativity) and the literature ample \cite{jung_hur-stab,MR2530163,MR3767651,MR4940662}.

\subsection*{Acknowledgments}

The text and proofs were supplied by the author, who assumes responsibility for the outcome. OpenAI's ChatGPT provided referee-style correctness audits, computational checks and literature searches. This interaction uncovered errors and prior relevant work and occasionally suggested applicable strategies and directions the investigation might follow. 


\section{Almost-spherical commuting tuples in tracial von Neumann algebras}\label{se:trc.alm.sph}

We remind the reader that the \emph{numerical range} \cite[Problem 210]{hal_hspb_2e_1982} of a Hilbert-space operator $T\in \cL(H)$, referred to in the statement of \Cref{thn:nrng.cntrl.nrm}, is
\begin{equation*}
  W(T)
  :=
  \left\{\Braket{v\mid Tv}\ :\ \|v\|=1\right\}
\end{equation*}
for an operator on a Hilbert space. The result will be an immediate consequence of the more specific version recorded in \Cref{th:expect.cls}.

Throughout, whether working in tracial von Neumann algebras $(M,\tau)$ generally or the matrix algebra $M_n$ with its usual tracial state $\mathrm{tr}$ specifically, the \emph{Hilbert-Schmidt norm} $\|x\|_2:=\tau(x^*x)^{1/2}$ \cite[(7) post Proposition V.2.19]{tak1} is always assumed normalized (and sometimes denoted by $\|\cdot\|_{2,\tau}$ for clarity). 

\begin{theorem}\label{th:expect.cls}
  Let $(M,\tau)$ be a von Neumann algebra equipped with a faithful normal tracial state, $a_i\in M$ a finite commuting family. Set also
  \begin{equation*}
    D:=D_{\rho}:=
    W^*\left(P((a_i):\rho([0,t]))\right)_{t\in [0,1]}
  \end{equation*}
  for
  \begin{equation}\label{eq:pean.crv}
    \begin{gathered}
      [0,1]
    \xrightarrow[\quad \text{continuous surjection}\quad]{\quad\rho\quad}
    \prod_{i\in I} \left\{z\in \bC\ :\ |z|\le \|a_i\|\right\};\\
    P(\bullet:\bullet):=\text{\emph{joint Haagerup-Schultz projections} \cite[Definition 6.5]{MR4152539}}.
    \end{gathered}    
  \end{equation}
  We have 
  \begin{equation}\label{eq:nnnorm.le.diam.w}
    \left\vvvert \left(a_i-E_D(a_i)\right)_{i\in I}\right\vvvert^2_{2,\tau}
    \le
    \mathrm{diam}~W\left(\sum_i a_i^* a_i\right),
  \end{equation}
  with the numerical range assessed relative to any concrete realization on a Hilbert space and $M\xrightarrow{E_D}D$ denoting the $\tau$-induced conditional expectation. 
\end{theorem}

\begin{remarks}\label{res:prec.applcbl}
  Some simple observations concerning the applicability of the various ingredients in \cite{MR4152539,MR4793775} to the present context are in order.

  \begin{enumerate}[(1),wide]
  \item Some of the ensuing considerations go through for countable families $(a_i)$ with $\sigma$-weakly convergent $\sum a_i^* a_i$. \cite[Lemma 2.21]{MR4152539} proves that poly-disks in $\bC^n$, i.e. the finite-component analogues of \Cref{eq:pean.crv}'s right-hand side, are continuous interval images. This is valid also for countable products:
    \begin{itemize}[wide]
    \item The \emph{Hahn-Mazurkiewicz} theorem \cite[Theorem 31.5]{wil_top} identifies such images precisely with the \emph{Peano spaces}, i.e. compact, metrizable, connected and locally connected.
    \item Compactness and connectedness are inherited by arbitrary products, as is local connectedness under the assumption of connectedness \cite[Theorem 27.13]{wil_top}.
    \item And finally, metrizability transports over to countable products if present for the compact factors thereof.
    \end{itemize}

  \item\label{item:res:prec.applcbl:mtrx.same.conv} Observe that the finite-tuple result in \Cref{th:expect.cls} recovers the matricial arbitrary-tuple variant \cite[Theorem A]{MR4793775} with little extra work: in that case weak (in any meaningful sense) and norm convergence coincide, and the conclusion transports over by the already-noted norm-Vietoris continuity \cite[Solution 220]{hal_hspb_2e_1982} of the closed numerical range.
    
  \item\label{item:res:prec.applcbl:aeae} For commuting matrices $A_i\in M_{n}$ and their respective normal approximants $B_i$, the proof of \cite[Theorem A]{MR4793775} at one point (effectively) recasts $\sum_i \|A_i-B_i\|_2^2$ as $\sum_i\|A_i\|_2^2-\sum_i\|B_i\|_2^2$. The analogue here reads
    \begin{equation}\label{eq:a.less.e}
      \begin{aligned}
        \left\vvvert \left(a_i-E_D(a_i)\right)_{i\in I}\right\vvvert^2_{2,\tau}
        =
        \sum_i \left\|a_i-E_D(a_i)\right\|^2_{2,\tau}
        &=
          \sum_i \left\|a_i\right\|^2_{2,\tau}-
          \sum_i\left\|E_D(a_i)\right\|^2_{2,\tau}\\
        &=
          \left\vvvert (a_i)\right\vvvert^2_{2,\tau}
          -
          \left\vvvert \left(E_D(a_i)\right)\right\vvvert^2_{2,\tau}.
      \end{aligned}      
    \end{equation}
    This follows formally from the very definition of $E:=E_D$ as the expectation associated to $\tau$: this entails $\tau(aE(b))=\tau\left(E(aE(b))\right)=\tau(E(a)E(b))$ (cf. \cite[Proposition V.2.36]{tak1} and its proof). 
  \end{enumerate}
\end{remarks}

It might be instructive to unwind \Cref{th:expect.cls} for a single \emph{SOT-quasinilpotent} operator $a\in M$: with $|a^n|^{1/n}\xrightarrow[n]{\text{strong}}0$ \cite[\S 2.3]{MR4152539}. We record the elementary observation in \Cref{le:qnilp.0.app}.

\begin{remark}\label{re:1qnilp}
  For SOT-quasinilpotent $a_i$ the statement amounts simply to the inequality 
  \begin{equation*}
    \sum_i \|a_i\|^2_{2,\tau}
    =
    \sum_i\tau\left(a_i^*a_i\right)
    \le
    \mathrm{diam}~W\left(\sum_i a_i^*a_i\right):
  \end{equation*}
  $E_D$ vanishes for SOT-quasinilpotent operators, as it preserves \emph{Brown measures} \cite[\S 1, p. 20]{zbMATH05570772} by \cite[Theorem 1.2]{MR4152539} and SOT-quasinilpotence is equivalent \cite[Corollary 2.7]{zbMATH05570772} to $0$-concentrated-Dirac Brown measures.
  
  As the left-hand side is in any event an element of the numerical range of $\sum_i a_i^*a_i$ (assumed convergent in the infinite-tuple setting) in the $\tau$-GNS representation, the claim follows from $0$'s containment in the numerical-range closure. For singletons $I$ this, in turn, is a general manifestation of SOT-quasinilpotence, independent of the present surrounding tracial scaffolding.
\end{remark}

\begin{lemma}\label{le:qnilp.0.app}
  For any Hilbert space $H$ and SOT-quasinilpotent $a\in \cL(H)$ 0 belongs to the approximate point spectrum of $a$. Consequently, $0\in \overline{W(a^*a)}$. 
\end{lemma}
\begin{proof}
  The two claims are mutually equivalent, for they both amount to $\inf_{\|v\|=1}\|av\|=0$. Were this not so,
  \begin{equation*}
    \exists\left(C>0\right)
    \forall\left(\|v\|=1\right)
    \left(\|a^n v\|\ge C^n\right).
  \end{equation*}
  In the last inequality one can substitute $|a^n|$ for $a^n$, whence
  \begin{equation*}
    \forall\left(\|v\|=1\right)
    \left(\||a^n|^{1/n} v\|\ge C\right)
  \end{equation*}
  by continuous functional calculus applied to $|a^n|$. Plainly, this contradicts SOT-quasinilpotence.
\end{proof}

\pf{th:expect.cls}
\begin{th:expect.cls}
  That the right-hand side is independent of the concrete operator realization $M\lhook\joinrel\xrightarrow{\pi}\cL(H)$ is a simple matter: for unit vectors $e\in H$ the bounds for $\Braket{e\mid \pi(a^*a)e}=\|\pi(a)e\|^2$ are $\|\pi(a)\|^2$ on the one hand and, on the other, $0$ if $\pi(a)$ is non-invertible and $\left\|\pi(a)^{-1}\right\|^{-2}$ otherwise. 

  Observe next that the first term
  \begin{equation*}
    \left\vvvert (a_i)_i\right\vvvert^2_{2,\tau}
    =
    \sum_i \tau\left(a^*_i a_i\right)
    =
    \Braket{\Lambda(1)\mid a \Lambda(1)}
    ,\quad
    \begin{gathered}
      a:=\sum_i a^*_i a_i\\
      M\xrightarrow[\quad\text{$\tau$-GNS realization}\quad]{\quad\Lambda\quad}L^2(\tau)
    \end{gathered}    
  \end{equation*}
  of \Cref{eq:a.less.e} belongs to the numerical range $W(a)$ in the $\tau$-GNS representation. The second term, on the other hand, is
  \begin{equation*}
    \left\vvvert \left(b_i:=E_D a_i\right)\right\vvvert^2_{2,\tau}
    =
    \sum_i \tau\left(b^*_i b_i\right)
    =
    \int_{\bC^I}\sum_i |\lambda_i|^2\ \mathrm{d}\nu_{(a_i)_i}(\lambda),
  \end{equation*}
  by Borel functional calculus, via the identifications \cite[(9.1) and discussion preceding it]{MR4152539}
  \begin{equation*}
    D
    \cong
    L^{\infty}([0,1],\sigma)
    ,\quad
    \nu_{(a_i)_i}=\rho_*\sigma
  \end{equation*}
  (cf. also \cite[Proposition 9.6]{MR4152539}). Given the convexity of the numerical range, the conclusion will follow from
  \begin{equation*}
    \left\{\sum_i|\lambda_i|^2
      \ :\
      (\lambda_i)_i\in
      \mathrm{supp}~\nu_{(a_i)}
    \right\}
    \subseteq
    \overline{W(a)}.
  \end{equation*}
  To check this, recall \cite[Proposition 8.6]{MR4152539} that the Brown-measure support is in any case contained in the \emph{left Harte spectrum} of $(a_i)$. Consequently \cite[Proposition 8.1(ii)]{MR4152539},
  \begin{equation*}
    \forall\left(\lambda=(\lambda_i)\in\mathrm{supp}~\nu_{(a_i)}\right)
    \left(\sum_i (\lambda_i-a_i)^*(\lambda_i-a_i)\text{ is not invertible}\right).
  \end{equation*}
  It follows that one can find norm-1 vectors $v$ with
  \begin{equation*}
    \sum_i \|(\lambda_i -a_i)v\|^2 \sim 0
    \xRightarrow{\quad}
    \sum_i \|a_i v\|^2 \sim \sum_i |\lambda_i|^2.
  \end{equation*}
  (``$\sim$'' meaning ``arbitrarily close''). Since $\sum_i \|a_i v\|^2\in W(a)$, this concludes the proof.
\end{th:expect.cls}

\section{$L^2$-to-$L^2$ normal approximants for almost-spherical matrices}\label{se:l2l2}

We turn next to the matricial $L^2$-$L^2$-stability branch of the note. A weaker version of \Cref{th:l2l2}, building in a uniform bound, will dispose of the more directly von-Neumann-algebraic content of the result.

\begin{theorem}\label{th:l2l2.bdd}
  Let $s\in\bZ_{\ge 0}$ and $K>0$. For every $\varepsilon>0$ there is a $\delta=\delta(\varepsilon,s,K)>0$ such that
  \begin{itemize}[wide]
  \item for all commuting matrix $s$-tuples $(a_i)_{1\le i\le s}\subseteq M_n$ of arbitrary size, with $\|a_i\|\le K$;
  \item satisfying $\left\|\sum_i a^*_i a_i-1\right\|_2<\delta$
  \end{itemize}
  there are commuting normal operators $b_i\in M_n$, $1\le i\le s$ with
  \begin{equation*}
    \left\vvvert\left(a_i-b_i\right)_i\right\vvvert_2
    :=
    \left(\sum_i \left\|a_i-b_i\right\|_2^2\right)^{\frac 12}    
    <\varepsilon.
  \end{equation*}  
\end{theorem}
\begin{proof}
  Consider
  \begin{equation}\label{eq:aij.cntr}
    \text{commuting }a_{i,j}\in M_{n_j}
    ,\quad    
    \begin{gathered}
      j\in \bZ_{\ge 0},\quad \|a_{i,j}\|\le K\\
      \lim_j \left\|\sum_i a^*_{i,j}a_{i,j}-1\right\|_{2}=0.
    \end{gathered}
  \end{equation}
  This produces mutually commuting $a_i:=(a_{i,j})_j$, $\|a_i\|\le K$ in a tracial \emph{ultraproduct} \cite[Proposition 5.4.1]{anan-pop} $(M,\tau):=\prod_{\omega}\left(M_{n_j},\mathrm{tr}\right)$ attached to a free ultrafilter $\omega$ on $\bZ_{\ge 0}$, spherical in the precise sense that $\sum_i a^*_i a_i=1$. This entails the normality of the $a_i$ either by \Cref{th:expect.cls} or the already-extant literature recalled in the Introduction. 
  
  The commutation relations $[a_i,a^*_i]=0$ just established pull back to tracial \emph{almost}-commutation: writing ``$\sim$'' for ``close to'' throughout, $[a_{i,j},a^*_{i,j}]\sim_{\|\cdot\|_2}0$. But then
  \begin{equation*}
    \begin{aligned}
      [a_{i,j},a^*_{i,j}]\sim_{\|\cdot\|_2}0
      \quad
      &
        \xRightarrow{\quad\text{assumed boundedness}\quad}
        \quad
        a_{i,j}\sim_{\|\cdot\|_2}\text{normal }b_{i,j}
        \quad
        \text{\cite[Corollary 3]{1002.3082v1}}\\
      &
        \xRightarrow{\quad}
        a_{i,j}\sim_{\|\cdot\|_2}\text{commuting normal }b'_{i,j}
        \quad
        \text{\cite[Theorem 4]{1002.3082v1}}
    \end{aligned}
  \end{equation*}
  (the last implication via \cite[\S 7, 1$^{st}$ paragraph]{1002.3082v1}, given that the $b_{i,j}$ $\|\cdot\|_2$-almost commute). This being the desired conclusion, we are done.
\end{proof}

\pf{th:l2l2}
\begin{th:l2l2}
  Given \Cref{th:l2l2.bdd} (and its proof), it suffices to similarly argue that a possibly \emph{un}bounded counterexample to the claim will produce a non-normal spherical commuting tuple in a tracial ultraproduct. To that end reprise \Cref{eq:aij.cntr} without the uniform boundedness assumption.

  An application of \cite[Lemma 2]{1002.3082v1} to the normal operators $\sum_i a^*_{i,j}a_{i,j}-1$ will produce projections $p_j\in M_{n_j}$ with
  \begin{itemize}[wide]
  \item the norm $p_j\left(\sum_i a^*_{i,j}a_{i,j}-1\right)p_j$ bounded in $j$, hence so too those of all $p_j a_{i,j}p_j$:
    \begin{equation*}
      \exists\left(K>0\right)
      \forall\left(i,j\right)
      \left(\|p_j a_{i,j} p_j\|\le K\right).
    \end{equation*}

  \item and
    \begin{equation*}
      \lim_j \left(\|1-p_j\|_2=\sqrt{\mathrm{rk}(1-p_j)}\right)=0
      ,\quad
      \mathrm{rk}:=\text{normalized rank}. 
    \end{equation*}
  \end{itemize}
  Now apply \Cref{le:l2.bd.linfty} to
  \begin{equation*}
    a_i:=a_{i,j}
    ,\quad
    b_i:= p_j a_{i,j} p_j
    ,\quad
    q(x,y)
    :\xlongequal{\text{commutator polynomial}}
    [x,y]
    :=
    xy-yx
  \end{equation*}
  to conclude that
  \begin{equation*}
    a'_i:=\left(p_j a_{i,j} p_j\right)_j
    \in
    (N,\tau)
    :=
    \prod_{\omega}\left(p_j M_{n_j}p_j,\mathrm{tr}\right)
    ,\quad
    \text{free ultrafilter $\omega$}
  \end{equation*}
  constitute a commuting family. Alternatively, one can apply \Cref{pr:lpbd} below, which will also yield $(a'_i)_i$'s being spherical (for $p_j a_{i,j} p_j$ are $L^2$-almost so): setting
  \begin{equation*}
    q(x_i):=\sum_i x^*_i x_i-1
    ,\quad
    s_i:=a_{i,j}
    ,\quad
    t_i:=p_j a_{i,j} p_j
  \end{equation*}
  for sufficiently large $j$, \Cref{pr:lpbd} indeed applies to    
  \begin{equation*}
    \text{norm-bounded }
    q(t_i)
    =
    \left(q(t_i)-q(s_i)\right)
    +
    q(s_i)
    ,\quad
    \begin{gathered}
      \mathrm{rk}\left(q(t_i)-q(s_i)\right)\sim 0
      \ \wedge\ 
      \|q(s_i)\|_2\sim 0
    \end{gathered}
  \end{equation*}
  to conclude that $\|q(t_i)\|_2\sim 0$. 
  
  Normality in $N$ and hence also approximability by a commuting normal family for large $j$ follows as in the proof of \Cref{th:l2l2.bdd}: having so approximated $p_j a_{i,j}p_j$ in $p_j M_{n_j}p_j$, simply add $1-p_j$ as a diagonal block in the full $M_{n_j}$.
\end{th:l2l2}

\begin{lemma}\label{le:l2.bd.linfty}
  Let $q=q\left(x_{1\le i\le t}\right)$ be a polynomial. There is a $t$-variable function $e=e_q$, 0-convergent at 0, with
  \begin{equation*}
    \forall \left(a_i,b_i\in M_n\right)
    \left(
      \|q(a_i)-q(b_i)\|_2
      \le e(\mathrm{rk}(a_i-b_i))
      \|q(a_i)-q(b_i)\|
    \right)
  \end{equation*}
  independently of $n$. 
\end{lemma}
\begin{proof}
  We have
  \begin{equation*}
    \|x\|_2
    =
    \sqrt{\frac 1n\sum_{i=1}^n \|x v_i\|^2}
    =
    \sqrt{\frac 1n\sum_{i=1}^{\mathrm{rank}~x} \|x v_i\|^2}
    \le
    \sqrt{\mathrm{rk}~x}\|x\|
  \end{equation*}
  for an orthonormal basis adapted to the decomposition $\left(\ker x\right)^{\perp}\oplus \ker x$, hence the conclusion from \cite[Lemma 3.3]{zbMATH08103245}'s bounding of the $(q(a_i)-q(b_i))$'s rank in terms of the ranks of $a_i-b_i$. 
\end{proof}

\begin{proposition}\label{pr:lpbd}
  Let $1\le p<\infty$ and $K>0$. For every $\varepsilon>0$ there is a $\delta=\delta(p,K,\varepsilon)$ such that
  \begin{equation*}
    \forall\left(x\in M_n\right)
    \left(\|x\|\le K\ \wedge\ x=x_{\mathrm{rk}}+x_p,\
      \begin{gathered}
        \mathrm{rk}~x_{\mathrm{rk}}<\delta\\
        \|x_p\|_p<\delta
      \end{gathered}
    \right)
    \xRightarrow{\quad}
    \|x\|_p<\varepsilon,
  \end{equation*}
  independently of $n\in \bZ_{>0}$. 
\end{proposition}
\begin{proof}
  Write
  \begin{equation*}
    \sigma_0(z)\ge \cdots\ge \sigma_{n-1}(z)
    ,\quad
    z\in M_n
  \end{equation*}
  for the non-increasingly ordered \emph{singular values} of an operator (\cite[Theorem 3.1.1]{hj_top_1994_mnet} and subsequent discussion). Recall \cite[Theorem 3.3.16(a)]{hj_top_1994_mnet} that
  \begin{equation*}
    \sigma_{i+j}(z+z')\le \sigma_i(z)+\sigma_j(z')
    ,\quad i+j\le n-1,
  \end{equation*}
  so that in particular, for $r:=\mathrm{rank}~x_{\mathrm{rk}}$, we have $\sigma_{i+r}(x)\le \sigma_i(x_p)$ (for $\sigma_{\ge r}(x_{\mathrm{rk}})$ vanish). This gives the estimate
  \begin{equation*}
    \|x\|_p^p
    =
    \frac{\sigma_i(x)^p}{n}
    \le
    \frac{r\|x\|^p+\sum_{i\ge 0}\sigma_{i+r}(x)^p}{n}
    \le
    \left(\mathrm{rk}~x_{\mathrm{rk}}\right)\|x\|^p
    +
    \|x_p\|_p^p.
  \end{equation*}
  The normalized rank and $L^p$ norm being small, the assumed boundedness of the operator norm $\|x\|$ will indeed force smallness for the entire expression. 
\end{proof}

\addcontentsline{toc}{section}{References}

\def\polhk#1{\setbox0=\hbox{#1}{\ooalign{\hidewidth
  \lower1.5ex\hbox{`}\hidewidth\crcr\unhbox0}}}


\Addresses

\end{document}